\documentclass[final,1p,10pt,number,sort&compress,nopreprintline]{elsarticle}
\usepackage{lmodern}
\usepackage{amsmath,amssymb,amsthm}
\usepackage[hidelinks]{hyperref}
\hypersetup{pdftitle={On a boundary value problem of Cegrell},pdfauthor={Van Thien Nguyen},
  pdfsubject={Pluripotential theory, MSC 2020: 32U15, 32W20}}
\newtheorem{theorem}{Theorem}[section]
\newtheorem{lemma}[theorem]{Lemma}
\newtheorem{proposition}[theorem]{Proposition}
\theoremstyle{definition}
\newtheorem{remark}[theorem]{Remark}
\newtheorem{example}[theorem]{Example}
\numberwithin{equation}{section}

\newcommand{\bB}{\mathbb{B}}
\newcommand{\bC}{\mathbb{C}}
\newcommand{\bR}{\mathbb{R}}

\newcommand{\po}{\partial\Omega}
\newcommand{\io}{\int_\Omega}
\newcommand{\U}{dd^cu}
\newcommand{\V}{dd^cv}

\newcommand{\cE}{\mathcal{E}}
\newcommand{\cF}{\mathcal{F}}
\newcommand{\cN}{\mathcal{N}}
\newcommand{\cS}{\mathcal{S}}
\newcommand{\PSH}{\operatorname{PSH}}

\begin{document}

\begin{frontmatter}
\title{On a boundary value problem of Cegrell}

\author{Van Thien Nguyen}
\ead{thiennv15@fe.edu.vn}
\affiliation{organization={FPT University},
  addressline={Education Zone, Hoa Lac High-Tech Park, Km~29,
    Thang~Long~Boulevard,~Hoa~Lac~Ward},
  city={Hanoi},
  country={Vietnam}}

\begin{abstract}
In this note, we give a negative answer to a question of Cegrell concerning the boundary values of plurisubharmonic functions. For each $n\geq 2$, we construct a function $u\in\cE(\bB^n)\cap C^\infty(\bB^n)$ such that $u\notin\cN(\bB^n,\widetilde u)$. Moreover, we determine the largest plurisubharmonic minorant $Q$ of $u-\widetilde u$ and prove that $\widetilde Q=\frac14\widetilde u$.
\end{abstract}

\end{frontmatter}

\section{Introduction}

Let $D$ be a bounded domain in $\bC$ and let $v\leq 0$ be a subharmonic function on $D$, $v\not\equiv-\infty$. By the Riesz decomposition theorem (see \cite[Section~6, p.~357]{Riesz1930}, \cite[Theorem~4.5.4]{Ransford1995}) we have
\begin{equation}\label{eq:riesz}
v(z)=h(z)+p(z),\qquad p(z)=-\int_D G_D(z,\xi)\,d\mu_v(\xi),
\end{equation}
where $h$ is the smallest harmonic majorant of $v$, $G_D$ is the positive Green function of $D$ and $\mu_v=\frac1{2\pi}\Delta v$. It is easy to see that the smallest harmonic majorant of $p$ is zero. In fact, if $k$ is a harmonic majorant of $p$, then $v\leq h+k$. Hence $h\leq h+k$, i.e., $k\geq 0$. On the other hand, $p\leq 0$.

Now let $\Omega$ be a bounded hyperconvex domain in $\bC^n$ and let $u\in\cE(\Omega)$. Denote by $\widetilde u$ the smallest maximal plurisubharmonic majorant of $u$. For $n=1$, it follows from (\ref{eq:riesz}) that $u-\widetilde u\in\cN(\Omega)$ (see Remark~\ref{rem:planar}). If $n\geq 2$, the function $u-\widetilde u$ need not be plurisubharmonic. In \cite[Section~2]{Ceg08} Cegrell asked if for each $u\in\cE(\Omega)$ there exists a function $\varphi\in\cN(\Omega)$ such that
\begin{equation}\label{eq:boundary}
\widetilde u+\varphi\leq u\leq\widetilde u.
\end{equation}
Equivalently, does every function $u\in\cE(\Omega)$ belong to $\cN(\Omega,\widetilde u)$? This question was also raised by {\AA}hag, Czy\.z, Lu and Rashkovskii in \cite[Section~6, (3), p.~3359]{ACLR}.

It was proved by Cegrell in \cite[Theorem~2.1]{Ceg08} that if $u\in\cE(\Omega)$ and $\io(\U)^n<\infty$, then one can choose $\varphi\in\cF(\Omega)$ in (\ref{eq:boundary}) such that
\[
\io(dd^c\varphi)^n\leq\io(\U)^n.
\]
Assume that there exists a function $w\in\PSH(\Omega)$, $w<0$, such that
\begin{equation}\label{eq:integral}
\io(-w)(\U)^n<\infty.
\end{equation}
If $(\U)^n$ vanishes on pluripolar sets, then $u\in\cN(\Omega,\widetilde u)$ (see \cite[Proposition~6.5]{Czyz}). In \cite[Theorem~5.1]{ACLR} the authors proved that (\ref{eq:integral}) implies $u\in\cN(\Omega,\widetilde u)$ for any $u\in\cE(\Omega)$. This result was announced by H.~H.~Ph\d{a}m in 2007 (see reference [69] in \cite{Czyz}).

In this note, we give a negative answer to Cegrell's question even for smooth plurisubharmonic functions on the unit ball.

\begin{theorem}\label{thm:main}
Let $\bB^n$ be the unit ball in $\bC^n$, $n\geq 2$. For $z=(z_1,z')\in\bB^n$, put
\begin{equation}\label{eq:ball}
H(z)=\frac{\|z\|^2-1}{|1-z_1|^2},\qquad
u(z)=H(z)\left(1+\frac{\|z'\|^2}{1-|z_1|^2}\right).
\end{equation}
Then $u\in\cE(\bB^n)\cap C^\infty(\bB^n)$, $\widetilde u=H$ and $u\notin\cN(\bB^n,\widetilde u)$. Moreover, $u-\widetilde u$ has a largest plurisubharmonic minorant $Q$ and $\widetilde Q=\frac14 H$.
\end{theorem}

In \cite[Section~6]{ACLR} the authors suggested considering functions with strong boundary singularities and referred to the example of Rashkovskii \cite[Example~4.5]{Rash22} concerning the Green--Poisson residual function of the pluricomplex Poisson kernel. The function $H$ in (\ref{eq:ball}) is precisely the pluricomplex Poisson kernel of $\bB^n$ with pole at $e_1=(1,0,\ldots,0)$ (see \cite{BPT}). For the construction of this kernel on smoothly bounded strongly pseudoconvex domains and on convex domains of finite type under suitable regularity assumptions, we refer the reader to \cite[Theorem~1.2]{BST21} and \cite[Theorem~1.1]{ABF26}, respectively.

In Section~\ref{sec:pre} we recall some properties of the Cegrell classes. In Section~\ref{sec:proof} we give a sufficient condition for a function $v$ to satisfy $\widetilde v=cH$, $c>0$ (Lemma~\ref{lem:majorant}). Applying this lemma to $u$ and $Q$, we obtain $\widetilde u=H$ and $\widetilde Q=H/4$, respectively. Observe that $u(z_1,0)=H(z_1,0)$, whereas
\[
Q(z_1,0)=\frac14 H(z_1,0).
\]
The latter equality follows from Proposition~\ref{pro:minorant}.

\section{Preliminaries}\label{sec:pre}

A bounded domain $\Omega\subset\bC^n$ is called hyperconvex if there exists a negative plurisubharmonic function $\rho$ on $\Omega$ such that $\{\rho<c\}\Subset\Omega$ for each $c<0$. Denote by $\PSH(\Omega)$ the set of all plurisubharmonic functions on $\Omega$ and by $\PSH^-(\Omega)$ the set of nonpositive plurisubharmonic functions on $\Omega$. We exclude the function identically equal to $-\infty$.

We recall the definitions of the Cegrell classes (see \cite{Ceg98,Ceg04,Ceg08}). Denote by $\cE_0(\Omega)$ the set of all functions $v\in\PSH^-(\Omega)\cap L^\infty(\Omega)$ such that
\[
\lim_{z\to\po}v(z)=0\quad\mbox{and}\quad\io(\V)^n<\infty.
\]
A function $v\in\PSH^-(\Omega)$ belongs to $\cF(\Omega)$ if there exists a sequence $\{v_j\}\subset\cE_0(\Omega)$ such that
\[
v_j\downarrow v\ \mbox{in }\Omega\quad\mbox{and}\quad
\sup_j\io(dd^cv_j)^n<\infty.
\]
We say that $v\in\PSH^-(\Omega)$ belongs to $\cE(\Omega)$ if for each open set $D\Subset\Omega$ there exists a function $v_D\in\cF(\Omega)$ such that $v_D=v$ on $D$. In particular,
\[
\PSH^-(\Omega)\cap L^\infty_{\rm loc}(\Omega)\subset\cE(\Omega).
\]

A function $v\in\PSH(\Omega)$ is said to be maximal if for each open set $D\Subset\Omega$ and each function $\psi\in\PSH(D)$ which is upper semicontinuous on $\overline D$, the inequality $\psi\leq v$ on $\partial D$ implies that $\psi\leq v$ on $D$. It follows from \cite[Corollary~4.3]{Czyz} that a function $v\in\cE(\Omega)$ is maximal if and only if $(\V)^n=0$.

For $v\in\cE(\Omega)$ we have $\widetilde v\in\cE(\Omega)$ (see \cite[Definition~4.4 and the discussion following (4.1)]{Czyz}). Put
\[
\cN(\Omega)=\{v\in\cE(\Omega)\colon\widetilde v=0\}.
\]
Let $H\in\cE(\Omega)$ be a maximal plurisubharmonic function. We say that $v\in\PSH^-(\Omega)$ belongs to $\cN(\Omega,H)$ if there exists a function $\varphi\in\cN(\Omega)$ such that
\[
H+\varphi\leq v\leq H
\]
(see \cite[Definition~2.1]{ACLR}). Observe that $\cN(\Omega,0)=\cN(\Omega)$. Indeed, if $\varphi\leq v\leq 0$ for some $\varphi\in\cN(\Omega)$ and $v\in\PSH^-(\Omega)$, then $v=\max\{\varphi,v\}\in\cE(\Omega)$ and hence $0=\widetilde\varphi\leq\widetilde v\leq 0$. The converse is clear. By \cite[Section~2]{ACLR}, if $v\in\cE(\Omega)$ and $v\leq H$, then $\widetilde v\leq H$.

\begin{remark}\label{rem:planar}
Assume that $n=1$ and $v\in\cE(\Omega)$. Since maximal subharmonic functions are harmonic, we have $h=\widetilde v$ in (\ref{eq:riesz}). Thus $\widetilde p=0$. Moreover, $h\leq 0$ implies that $v\leq p\leq 0$. By \cite[Definition~4.4 and Theorem~4.5]{Ceg04} we have
\[
p=\max\{v,p\}\in\cE(\Omega).
\]
Hence $p\in\cN(\Omega)$ and $v=\widetilde v+p\in\cN(\Omega,\widetilde v)$.
\end{remark}

Let $\mu$ be a nonnegative measure vanishing on pluripolar sets in $\Omega$ and assume that $\mu=(\V)^n$ for some $v\in\cN(\Omega)$. It was proved by {\AA}hag, Cegrell, Czy\.z and Ph\d{a}m in \cite[Theorem~3.7]{ACCP09} that for each maximal function $H\in\cE(\Omega)$ there exists a unique function $w\in\cN(\Omega,H)$ such that $(dd^cw)^n=\mu$. In \cite[Corollary~1.4]{DDLP25} Do, Do, Le and Ph\d{a}m deduced a version of this result in the class $\cN^a(\Omega,H)$ from their theorem on the non-pluripolar Monge--Amp\`ere equation (see \cite[Theorem~1.2]{DDLP25}). Here $\cN^a(\Omega,H)$ is defined as $\cN(\Omega,H)$ with the additional requirement that $(dd^c\varphi)^n$ vanish on pluripolar sets. Recently, Badiane, Lu, Sambou and Zeriahi \cite{BLSZ26} studied functions of finite energy with respect to a given maximal plurisubharmonic function $H$ which may be unbounded. In these results $H$ is given. In (\ref{eq:boundary}) we are given $u$ and $H=\widetilde u$.

\section{Proof of the main theorem}\label{sec:proof}

In what follows we assume that $n\geq 2$. Let $H$ and $u$ be defined by (\ref{eq:ball}). We have $2H\leq u\leq H$ on $\bB^n$ and $u(z_1,0)=H(z_1,0)$. In particular,
\[
\lim_{z\to\xi}u(z)=\lim_{z\to\xi}H(z)=0,\qquad
\xi\in\partial\bB^n\setminus\{e_1\}.
\]

We will use the biholomorphic mapping
\[
\bB^n\ni(z_1,z')\longmapsto
(w,\zeta)=\left(\frac{1+z_1}{1-z_1},\frac{z'}{1-z_1}\right)\in\cS,
\]
where
\[
\cS=\{(w,\zeta)\in\bC\times\bC^{n-1}\colon
\operatorname{Re}w>\|\zeta\|^2\}.
\]
It follows from the definition that maximality is preserved under biholomorphic mappings. Applying this observation to the above mapping and its inverse, we see that the smallest maximal majorant is also preserved. For simplicity, we use the same letters for functions on $\bB^n$ and the corresponding functions on $\cS$. Unless otherwise stated, all the Cegrell classes considered below are taken on $\bB^n$.

Put
\[
x=\operatorname{Re}w=\frac{1-|z_1|^2}{|1-z_1|^2},\qquad
s=\|\zeta\|^2=\frac{\|z'\|^2}{|1-z_1|^2},\qquad t=\frac{s}{x}.
\]
Then $0\leq t<1$ and
\begin{equation}\label{eq:model}
H=-x+s=x(t-1),\qquad u=-x+\frac{s^2}{x}=x(t^2-1).
\end{equation}
It is clear that $H$ is plurisubharmonic and its Levi form has rank $n-1$. Hence $(dd^cH)^n=0$, i.e., $H$ is maximal.

Let $(a,\eta)\in\bC\times\bC^{n-1}$ and put $b=\sum_{j=1}^{n-1}\overline{\zeta_j}\eta_j$. Since $\partial x(a)=a/2$ and $\partial s(\eta)=b$, we have
\begin{equation}\label{eq:levi}
\begin{aligned}
\mathcal L_u(w,\zeta\,;a,\eta)
&=\frac{2s}{x}\|\eta\|^2+\frac{2}{x}|b|^2
-\frac{2s}{x^2}\operatorname{Re}(a\overline b)
+\frac{s^2}{2x^3}|a|^2\\
&=\frac{2s}{x}\|\eta\|^2+
\frac{2}{x}\left|b-\frac{s}{2x}a\right|^2\geq 0.
\end{aligned}
\end{equation}
Thus $u$ is plurisubharmonic on $\cS$ and strictly plurisubharmonic at each point $(w,\zeta)$ with $\zeta\neq 0$. In particular, $u\in\cE(\bB^n)\cap C^\infty(\bB^n)$.

Since $u\leq\widetilde u\leq H$, the function $\widetilde u$ also tends to zero at each point of $\partial\bB^n\setminus\{e_1\}$. In general these boundary limits do not characterize $H$. In fact, Wang \cite[Theorem~1.2]{Wang26} gave examples of maximal plurisubharmonic functions on the unit ball having the same boundary values outside $\{e_1\}$ which are not constant multiples of $H$. To apply the uniqueness theorem of Bracci, Patrizio and Trapani \cite[Theorem~7.1]{BPT} we would have to show that
\[
\lim_{z\to e_1}\frac{\widetilde u(z)}{H(z)}=1.
\]

\begin{remark}
The function $H$ is not pluri-quasibounded. Indeed, the set $\{e_1\}$ is boundary pluripolar, since the function
\[
z\longmapsto\log\frac{|1-z_1|}{2}
\]
is negative and plurisubharmonic on $\bB^n$ and tends to $-\infty$ at $e_1$. By the uniqueness assertion in \cite[Theorem~5.1]{Nil26}, the only pluri-quasibounded maximal plurisubharmonic function with boundary values zero outside $\{e_1\}$ is the zero function.
\end{remark}

To show that $\widetilde u=H$ we need the following lemma.

\begin{lemma}\label{lem:majorant}
Let $c>0$ and $v\in\PSH(\cS)$. Assume that
\[
-cx\leq v\leq cH\quad\mbox{on }\cS
\]
and
\[
\lim_{\cS\ni(w,\zeta)\to p}v(w,\zeta)=0\quad\mbox{for each }p\in\partial\cS,
\]
where $\partial\cS$ denotes the boundary of $\cS$ in $\bC^n$. Then $\widetilde v=cH$.
\end{lemma}

\begin{proof}
Since $v$ is negative and locally bounded, the corresponding function on $\bB^n$ belongs to $\cE(\bB^n)$. By the maximality of $cH$ we have $\widetilde v\leq cH$.

Fix $\alpha\in\bC^{n-1}$ and put
\[
L_\alpha(w,\zeta)=c\left(-x+2\operatorname{Re}
\sum_{j=1}^{n-1}\zeta_j\overline{\alpha_j}-\|\alpha\|^2\right).
\]
Then $L_\alpha$ is pluriharmonic on $\cS$ and
\begin{equation}\label{eq:affine}
cH(w,\zeta)-L_\alpha(w,\zeta)=c\|\zeta-\alpha\|^2.
\end{equation}
Thus it is enough to show that $L_\alpha\leq\widetilde v$ for each $\alpha\in\bC^{n-1}$.

For $\epsilon>0$, let
\[
v_\epsilon(w,\zeta)=L_\alpha(w,\zeta)
-\epsilon(1+x+\log|1+w|).
\]
We claim that $\{v_\epsilon>v\}\Subset\cS$. In fact, for each $p\in\partial\cS$, by (\ref{eq:affine}) and the assumption on $v$ we get
\[
\limsup_{\cS\ni(w,\zeta)\to p}(v_\epsilon(w,\zeta)-v(w,\zeta))\leq-\epsilon.
\]
On the other hand, since $v\geq-cx$ and $\|\zeta\|^2<x$, we have
\begin{align*}
v_\epsilon-v
&\leq 2c\|\alpha\|\sqrt{x}-\epsilon x-\epsilon\log|1+w|\\
&\leq \frac{c^2\|\alpha\|^2}{\epsilon}-\epsilon\log|1+w|.
\end{align*}
It follows from $\|\zeta\|^2<x\leq|w|$ that $|w|\to\infty$ as $\|(w,\zeta)\|\to\infty$ in $\cS$. Hence $v_\epsilon-v\to-\infty$ as $\|(w,\zeta)\|\to\infty$. This proves our claim.

Take a domain $D\Subset\cS$ such that $\overline{\{v_\epsilon>v\}}\subset D$. Then $v_\epsilon\leq v\leq\widetilde v$ on $\cS\setminus D$. Since $v_\epsilon$ is pluriharmonic on $\cS$, by the maximality of $\widetilde v$ we get $v_\epsilon\leq\widetilde v$ on $D$. Letting $\epsilon\downarrow 0$ we obtain $L_\alpha\leq\widetilde v$ on $\cS$. Taking the supremum over all $\alpha\in\bC^{n-1}$ we get $cH\leq\widetilde v$.
\end{proof}

By (\ref{eq:model}), $-x\leq u\leq H$. Moreover, $2H\leq u\leq H$ and $H=s-x$ tends to zero at each point of $\partial\cS$. Thus, by Lemma~\ref{lem:majorant}, $\widetilde u=H$.

We shall now determine the largest plurisubharmonic minorant of $u-H$. We have
\begin{equation}\label{eq:difference}
u-H=\frac{s}{x}H=\frac{s^2}{x}-s
=x\left(\frac{s}{x}-\frac12\right)^2-\frac{x}{4}.
\end{equation}

\begin{proposition}\label{pro:minorant}
Let $u$ and $H$ be as in (\ref{eq:model}). Then the largest plurisubharmonic minorant of $u-H$ is given by
\begin{equation}\label{eq:Q}
Q(w,\zeta)=
\begin{cases}
-\dfrac{x}{4}&\text{if }\ 0\leq s\leq\dfrac{x}{2},\\[6pt]
\dfrac{s^2}{x}-s&\text{if }\ \dfrac{x}{2}<s<x.
\end{cases}
\end{equation}
Moreover, $\widetilde Q=\frac14 H$.
\end{proposition}

\begin{proof}
Let $\varphi\in\PSH(\cS)$ be such that $\varphi\leq u-H$. Fix $w\in\bC$, $x=\operatorname{Re}w>0$. For $\|\zeta\|^2=x/2$ we have
\[
\varphi(w,\zeta)\leq u(w,\zeta)-H(w,\zeta)
=\frac{s^2}{x}-s=-\frac{x}{4}.
\]
By the maximum principle applied to the function $\zeta\mapsto\varphi(w,\zeta)$ on the ball $B(0,\sqrt{x/2})\subset\bC^{n-1}$ we get
\[
\varphi(w,\zeta)\leq-\frac{x}{4}\quad\text{for }\ \|\zeta\|^2\leq\frac{x}{2}.
\]
Consequently,
\begin{equation}\label{eq:slices}
\begin{aligned}
\varphi&\leq-\frac{x}{4}\leq\frac14 H
&&\text{if }\ 0\leq s\leq x/2,\\
\varphi&\leq\frac{s}{x}H\leq\frac12 H\leq\frac14 H
&&\text{if }\ x/2\leq s<x.
\end{aligned}
\end{equation}
In particular, $\varphi\leq Q$.

For $1/2\leq a\leq 1$ the function $(2a-1)s-a^2x$ is plurisubharmonic on $\cS$. Since
\[
(2a-1)s-a^2x=\frac{s^2}{x}-s-x\left(a-\frac{s}{x}\right)^2,
\]
the maximum is attained at $a=\max\{1/2,s/x\}$. Thus
\[
Q=\max_{1/2\leq a\leq 1}\{(2a-1)s-a^2x\}\leq u-H.
\]
The function $Q$ is continuous by (\ref{eq:Q}). On each closed disc in $\cS$ lying in a complex line, take $a$ for which the maximum is attained at the center of the disc. The submean inequality for $(2a-1)s-a^2x$ gives the same inequality for $Q$ at this point. Hence $Q$ is plurisubharmonic.

By (\ref{eq:difference}), both $H$ and $-x/4$ are plurisubharmonic minorants of $u-H$. It follows from (\ref{eq:slices}) that
\[
\max\{H,-x/4\}\leq Q\leq\frac14H.
\]
In particular, $Q$ tends to zero at each point of $\partial\cS$. Applying Lemma~\ref{lem:majorant} with $c=1/4$ we get $\widetilde Q=\frac14 H$.
\end{proof}

\begin{samepage}
\begin{proof}[Proof of Theorem~\ref{thm:main}]
We have already proved that $u\in\cE(\bB^n)\cap C^\infty(\bB^n)$ and $\widetilde u=H$. Assume that $u\in\cN(\bB^n,\widetilde u)$. Then there exists a function $\varphi\in\cN(\bB^n)$ such that
\[
H+\varphi\leq u\leq H.
\]
By Proposition~\ref{pro:minorant}, $\varphi\leq Q$. Hence
\[
0=\widetilde\varphi\leq\widetilde Q=\frac14 H<0,
\]
which is a contradiction.
\end{proof}
\end{samepage}

\begin{remark}
To prove that $u\notin\cN(\bB^n,\widetilde u)$ it is enough to use (\ref{eq:slices}). Moreover, the constant $1/4$ in the inequality $\varphi\leq H/4$ cannot be replaced by any $c>1/4$. In fact, for $\varphi=-x/4$ we have $\varphi\leq u-H$ and
\[
\varphi(w,0)=\frac14H(w,0)>cH(w,0).
\]
Going back to $\bB^n$, for $0<r<1$ we have
\[
(u-H)(re_1)=0,\qquad
Q(re_1)=-\frac{1+r}{4(1-r)}\longrightarrow-\infty
\quad\mbox{as }r\to 1^-.
\]
\end{remark}

\begin{remark}
Since $Q\in\cE(\bB^n)$, we have
\[
u\in\cN(\bB^n,H)\quad\Longleftrightarrow\quad Q\in\cN(\bB^n).
\]
Indeed, if $H+\varphi\leq u$ for some $\varphi\in\cN(\bB^n)$, then $\varphi\leq Q\leq 0$ and hence $\widetilde Q=0$. The converse follows from $H+Q\leq u\leq H$.

It also follows from \cite[Proposition~4.1]{Hed10} that there is no sequence $\{\varphi_j\}\subset\cF(\bB^n)$ such that
\[
\sum_{j=1}^\infty\varphi_j\not\equiv-\infty,\qquad
\sum_{j=1}^\infty\varphi_j\leq u-H.
\]
In fact, such a sum would be a plurisubharmonic minorant of $u-H$ and hence would be less than or equal to $Q$. By the characterization of $\cN(\bB^n)$ due to Hed this would imply that $Q\in\cN(\bB^n)$.
\end{remark}

\begin{remark}
It follows from \cite[Theorem~2.1]{Ceg08} that $\int_{\bB^n}(\U)^n=\infty$. We can also see this directly. Take a ball $D\Subset\cS$ such that $\overline D\subset\{\zeta\neq 0\}$. By (\ref{eq:levi}),
\[
0<\int_D(\U)^n<\infty.
\]
For each $\alpha\in\bR$ the mapping $(w,\zeta)\mapsto(w+i\alpha,\zeta)$ leaves $u$ invariant. Taking a sequence of pairwise disjoint translates of $D$ by these mappings we get
\[
\int_{\bB^n}(\U)^n=\int_{\cS}(\U)^n=\infty.
\]
Since $u$ is smooth on $\bB^n$, the measure $(\U)^n$ has a smooth density and vanishes on pluripolar sets. Since $u\notin\cN(\bB^n,\widetilde u)$, by \cite[Theorem~5.1]{ACLR} we have
\[
\int_{\bB^n}(-\psi)(\U)^n=\infty
\]\nopagebreak
for each $\psi\in\PSH(\bB^n)$, $\psi<0$.

We give a direct proof of the last assertion. Put $w=x+iy$. It follows from (\ref{eq:levi}) that the determinant of the Levi matrix of $u$ in the coordinates $(w,\zeta)$ is equal to
\[
\frac{2}{x}\left(\frac{2s}{x}\right)^{n-1}\frac{s^2}{4x^2}
=\frac{2^{n-2}}{x}\left(\frac{s}{x}\right)^{n+1}.
\]
Indeed, for $s>0$ the determinant of the linear mapping
\[
(a,\eta)\longmapsto\left(b-\frac{s}{2x}a,\eta\right)
\]
is equal to $-s/(2x)$. For $s=0$ both sides vanish.

Let $\psi\in\PSH(\bB^n)$, $\psi<0$. Take $m>0$ such that $\psi(z)\leq-m$ for $\|z\|\leq 1/2$. For each $\xi\in\partial\bB^n$, by the maximum principle we have
\[
\psi(\lambda\xi)\leq\frac{m}{\log 2}\log|\lambda|,\qquad
1/2<|\lambda|<1.
\]
Here we have used the fact that
\[
\limsup_{|\lambda|\to 1^-}\psi(\lambda\xi)\leq 0.
\]
Since $-2\log r\geq 1-r^2$ for $0<r<1$, there exists a constant $c>0$ such that
\[
-\psi(z)\geq c(1-\|z\|^2)=\frac{4c(x-s)}{|1+w|^2}.
\]
Recall that in the coordinates $(w,\zeta)=(\zeta_0,\zeta_1,\ldots,\zeta_{n-1})$ we have
\[
(\U)^n=C_n\det\left(\frac{\partial^2u}{\partial \zeta_j\partial\overline \zeta_k}\right)_{j,k=0}^{n-1}\,dV,
\]
where $C_n>0$ depends only on $n$ and the normalization of $d^c$.
On the set
\[
\{(w,\zeta)\in\cS\colon x\geq 1,\ |y|\leq x,\ x/4\leq s\leq x/2\}
\]
we have $-\psi\geq 2c/(5x)$ and $(\U)^n\geq (c_1/x)\,dV$, where $dV$ denotes the Lebesgue measure on $\bC^n$ and $c_1>0$. Since the volume of $\{\zeta\in\bC^{n-1}\colon x/4\leq\|\zeta\|^2\leq x/2\}$ is $c_2x^{n-1}$, we obtain
\[
\int_{\bB^n}(-\psi)(\U)^n\geq c_3\int_1^\infty x^{n-2}\,dx=\infty,
\]
where $c_2$ and $c_3$ are positive constants.
\end{remark}

We end this note with an example on the unit bidisc. It shows that a function $v$ may belong to $\cN(P,\widetilde v)$ and have infinite total Monge--Amp\`ere mass.

\begin{example}
Let $P$ denote the unit bidisc in $\bC^2$. In \cite[Example~2.4]{CA06} Czy\.z and {\AA}hag constructed a function $v_0\in\cE_0(P)$ such that the function $U(z)=v_0(z)+|z_2|^2$ satisfies $\int_P(dd^cU)^2=\infty$. Put
\[
K(z)=|z_2|^2-1,\qquad v=U-1=K+v_0.
\]
Then $v\in\cE(P)$, $\int_P(\V)^2=\infty$ and $v\leq K$. Since $K$ is maximal, $\widetilde v\leq K$. For each $\epsilon>0$, we have $K-\epsilon\leq v\leq\widetilde v$ outside a relatively compact subset of $P$, since $v_0$ tends to zero at the boundary of $P$. By the maximality of $\widetilde v$ we get $K-\epsilon\leq\widetilde v$ on $P$. Letting $\epsilon\downarrow 0$ we obtain $\widetilde v=K$. Finally, $v_0\in\cE_0(P)\subset\cN(P)$ implies that $v\in\cN(P,\widetilde v)$.
\end{example}


\begin{thebibliography}{HD}

\bibitem{ACCP09}
P. \AA hag, U. Cegrell, R. Czy\.z, H.H. Ph\d{a}m,
\emph{Monge-Amp\`ere measures on pluripolar sets},
J. Math. Pures Appl. (9) {92} (2009), no. 6, 613-627.

\bibitem{ACLR}
P. \AA hag, R. Czy\.z, C.H. Lu, A. Rashkovskii,
\emph{Geodesic connectivity and rooftop envelopes in the Cegrell classes},
Math. Ann. {391} (2025), 3333-3361.

\bibitem{ABF26}
L. Arosio, F. Bracci, M. Fiacchi,
\emph{The pluricomplex Poisson kernel for convex finite-type domains},
J. Lond. Math. Soc. (2) {114} (2026), e70658.

\bibitem{BLSZ26}
P. Badiane, C.H. Lu, S. Sambou, A. Zeriahi,
\emph{Complex Monge-Amp\`ere equations with boundary values: a variational approach},
arXiv:2610.13478.

\bibitem{BPT}
F. Bracci, G. Patrizio, S. Trapani,
\emph{The pluricomplex Poisson kernel for strongly convex domains},
Trans. Amer. Math. Soc. {361} (2009), 979-1005.

\bibitem{BST21}
F. Bracci, A. Saracco, S. Trapani,
\emph{The pluricomplex Poisson kernel for strongly pseudoconvex domains},
Adv. Math. {380} (2021), 107577.

\bibitem{Ceg98}
U. Cegrell,
\emph{Pluricomplex energy},
Acta Math. {180} (1998), 187-217.

\bibitem{Ceg04}
U. Cegrell,
\emph{The general definition of the complex Monge-Amp\`ere operator},
Ann.\ Inst.\ Fourier (Grenoble) {54} (2004), 159-179.

\bibitem{Ceg08}
U. Cegrell,
\emph{A general Dirichlet problem for the complex Monge-Amp\`ere operator},
Ann. Polon. Math. {94} (2008), 131-147.

\bibitem{Czyz}
R. Czy\.z,
\emph{The complex Monge-Amp\`ere operator in the Cegrell classes},
Dissertationes Math. {466} (2009), 83 pp.

\bibitem{CA06}
R. Czy\.z, P. \AA hag,
\emph{The connection between the Cegrell classes and compliant functions},
Math. Scand. {99} (2006), 87-98.

\bibitem{DDLP25}
T.D. Do, H.-S. Do, V.T. Le, N.T.C. Pham,
\emph{A Dirichlet type problem for non-pluripolar complex Monge-Amp\`ere equations},
Acta Math. Vietnam. {50} (2025), no. 3, 305-328.

\bibitem{Hed10}
L. Hed,
\emph{Approximation of negative plurisubharmonic functions with given boundary values},
Internat. J. Math. {21} (2010), no. 9, 1135-1145.

\bibitem{Nil26}
M. Nilsson,
\emph{Quasibounded solutions to the complex Monge-Amp\`ere equation},
Bull. Lond. Math. Soc. {58} (2026), no. 4, e70340.

\bibitem{Ransford1995}
T. Ransford,
\emph{Potential Theory in the Complex Plane},
London Math. Soc. Student Texts, {28}, Cambridge University Press, Cambridge, 1995.

\bibitem{Rash22}
A. Rashkovskii,
\emph{Rooftop envelopes and residual plurisubharmonic functions},
Ann. Polon. Math. {128} (2022), no. 2, 159-191.

\bibitem{Riesz1930}
F. Riesz,
\emph{Sur les fonctions subharmoniques et leur rapport \`a la th\'eorie du potentiel. Seconde partie},
Acta Math. {54} (1930), 321-360.

\bibitem{Wang26}
X. Wang,
\emph{On the pluricomplex Poisson kernel and the associated complex Monge-Amp\`ere equation},
arXiv:2609.15572.

\end{thebibliography}
\end{document}